\documentclass[11pt,a4paper]{article}
\usepackage[T1]{fontenc}
\usepackage{lmodern,microtype}
\usepackage[margin=27mm]{geometry}
\usepackage{amsmath,amssymb,amsthm}
\usepackage{tikz}
\usepackage[hidelinks]{hyperref}
\hypersetup{pdftitle={Adjacent cubic vertices in minimal bricks},
 pdfsubject={Perfect matchings and edge deletion in bricks}}
\newtheorem{theorem}{Theorem}[section]
\newtheorem{lemma}[theorem]{Lemma}
\newtheorem{proposition}[theorem]{Proposition}

\theoremstyle{definition}

\numberwithin{equation}{section}
\newcommand{\src}[1]{\textnormal{\cite{#1}}\nobreakspace\ignorespaces}
\newcommand{\odd}{o}
\newcommand{\Vb}{V_{\!3}}
\newcommand{\cut}{\partial}
\newcommand{\disj}{\mathbin{\dot\cup}}
\newcommand{\doi}[2]{\href{https://doi.org/#1}{#2}}
\makeatletter
\renewcommand{\@maketitle}{%
  \begin{center}
  {\LARGE\@title\par}
  \ifx\@author\@empty\else
    \medskip{\large\begin{tabular}[t]{c}\@author\end{tabular}\par}
  \fi
  \ifx\@date\@empty\else\medskip{\large\@date\par}\fi
  \end{center}}
\makeatother
\title{A proof of Lov\'asz's conjecture on minimal bricks%
\thanks{This work was supported by the National Natural Science
Foundation of China (Grant Nos.~12671408 and 12271235), and
the Natural Science Foundation of Fujian Province of China
(Grant No.~2026J002034).}}

\author{
Guantao Chen$^{1}$ \qquad
Xing Feng$^{2}$\thanks{Corresponding author.
E-mail: \href{mailto:qyfengxing@163.com}{qyfengxing@163.com}.}
\qquad
Fuliang Lu$^{3}$\\[12pt]
{\small $^{1}$Department of Mathematics and Statistics,
Georgia State University,}\\
{\small Atlanta, GA, USA}\\[5pt]
{\small $^{2}$School of Science, Jimei University,
Xiamen, Fujian, China}\\[5pt]
{\small $^{3}$School of Mathematics and Statistics \&
Fujian Key Laboratory of}\\
{\small Granular Computing and Applications,
Minnan Normal University,}\\
{\small Zhangzhou, Fujian, China}
}
\date{}

\begin{document}
\maketitle

\begin{abstract}
A $3$-connected graph is a brick if the deletion of any two distinct
vertices leaves a graph with a perfect matching. A brick $G$ is minimal
if $G-e$ is not a brick for any edge $e$ of $G$. Lov\'asz conjectured
that every minimal brick has two adjacent vertices of degree three.
We confirm the conjecture in this paper.
\end{abstract}


\section{Introduction}\label{sec:intro}

All graphs considered in this paper are finite and undirected, without
loops. Unless otherwise stated, they are simple. In contracting a set of
vertices we delete loops and retain parallel edges. We follow Bondy and
Murty~\cite{BM} for graph terminology and Lov\'asz and Plummer~\cite{LP}
and Lucchesi and Murty~\cite{LM} for terminology concerning matchings.

A graph $G$ of order at least two is \emph{bicritical} if
$G-\{u,v\}$ has a perfect matching for any two distinct vertices $u$
and $v$ of $G$. A $3$-connected bicritical graph is a \emph{brick}.
A brick $G$ is \emph{minimal} if, for every $e\in E(G)$, the graph
$G-e$ is not a brick. Every minimal brick is simple, since the deletion of one
of two parallel edges preserves both $3$-connectivity and bicriticality.

A vertex of degree three is called a \emph{cubic vertex}. Let
$\Vb(G)$ denote the set of cubic vertices of $G$. De Carvalho,
Lucchesi and Murty \cite{CLM0630}
showed that each minimal brick contains at least one cubic vertex,
which was conjectured by Lov\'asz. Norine and Thomas~\cite{NT06}
proved that every minimal brick has at least three cubic vertices.
Lin, Zhang and Lu~\cite{LZL} improved this bound to four.
 Bruhn and Stein~\cite{BS1419} provided a linear
lower bound for the number of vertices of degree at most 4 in minimal
bricks. He and Lu \cite{hl} proved that every solid minimal brick $G$
has at least $2|V (G)|/5$ cubic vertices. Feng \cite{F2522} showed
that each minimal brick $G$, with $d(G)\ge 4.6$,
contains more than $|V (G)|/5$ cubic vertices and each minimal brick
contains more than $|V (G)|/5$ vertices of degree at most four.

For the structure of the subgraph induced by cubic vertices,
Lov\'asz conjectured that every minimal brick $G$ contains two
adjacent cubic vertices, that is $\Vb(G)$ is not independent in
$G$ (see~\cite[Conjecture 5.3.2]{YL09}). Chen, Feng and
Lu~\cite{CFL} proved that every minimal brick has two
cubic vertices at distance at most two and that the conjecture holds
for minimal bricks of average degree at least $9/2$. Chen and Ma~\cite[Theorem~1.2]{CM}
proved that for every claw-free minimal brick $G$,
\[
       |E(G[\Vb(G)])|\ge |\Vb(G)|\ge 4|V(G)|/5.
\]
We prove Lov\'asz's conjecture in the following equivalent form.

\begin{theorem}\label{main}
Let $G$ be a simple brick. If $\Vb(G)$ is independent, then $G$ has
an edge $xy$ such that $d_G(x),d_G(y)\ge4$ and $G-xy$ is a brick.
\end{theorem}

The paper is organized as follows. In the next section, we recall
some results on barriers, retracts and strictly thin edges. In
Section~\ref{sec:choice}, we show how to choose an edge $xy$ of $G$
for deletion. In Section~\ref{sec:forest}, we study some properties
of barriers and vertex cuts in matching covered graphs whose retracts
are simple bricks. In Section~\ref{sec:delete}, we study the structure
of $G-xy$. Finally, we prove Theorem~\ref{main} in Section~\ref{sec:proof}.

\section{Barriers and retracts}\label{sec:pre}
A  vertex is covered by a matching if it is incident with some
edge of this matching. A \emph{perfect matching} of a graph $G$ is
a matching covering every vertex of $G$. We allow the empty
matching when $G$ has order zero. A connected graph with at least
one edge is \emph{matching covered} if each edge belongs to a
perfect matching. Every brick $G$
is matching covered, since for each edge $uv$ a perfect matching of
$G-\{u,v\}$ extends to one of $G$ containing $uv$.

Let $\odd(G)$ denote the number of odd components of $G$, that is,
components of odd order. The following is the well-known Tutte's
perfect matching theorem.

\begin{theorem}\label{tutte}
\src{Tutte}A graph $G$ has a perfect matching if and only if
$\odd(G-X)\le |X|$ for every $X\subseteq V(G)$.
\end{theorem}

Let $G$ be a graph with a perfect matching. A set $X\subseteq V(G)$
is a \emph{barrier} of $G$ if $\odd(G-X)=|X|$. A barrier is
\emph{nontrivial} if it contains at least two vertices. Maximality
of a barrier is with respect to inclusion. A graph is
\emph{factor-critical} if  the deletion of any
one vertex leaves a graph with a perfect matching.

\begin{theorem}\label{barriers}
\src{LM}Let $G$ be a graph with a perfect matching.
\begin{enumerate}
\item[\textup{(i)}] For any two distinct vertices $a,b$ of $G$,
$G-\{a,b\}$ has a perfect matching if and only if no barrier of $G$
contains both $a$ and $b$.
\item[\textup{(ii)}] If $X$ is a maximal barrier of $G$, then each
component of $G-X$ is factor-critical.
\item[\textup{(iii)}] If $G$ is matching covered, its maximal barriers
partition $V(G)$ and, when $|V(G)|\ge4$, $G$ is $2$-connected.
\end{enumerate}
\end{theorem}

For $X\subseteq V(G)$, let $N_G(X)$ denote the set of vertices in
$V(G)\setminus X$ adjacent to some vertex in $X$. We write $N_G(v)$
for $N_G(\{v\})$. Let $\cut_G(X)$ be the set of edges of $G$ with
exactly one end in $X$.

We present two inequalities for a brick $G$. For $X\subseteq V(G)$
with $|X|\ge2$, choose distinct vertices $a,b\in X$. Since
$G-\{a,b\}$ has a perfect matching, applying Theorem~\ref{tutte}
to $G-\{a,b\}$ and $X\setminus\{a,b\}$ gives
\begin{equation}\label{bic}
                      \odd(G-X)\le |X|-2.
\end{equation}
If $I$ is a nonempty independent set of $G$, then each vertex of
$I$ is isolated in $G-N_G(I)$. As $|N_G(I)|\ge3$ by $3$-connectivity,
\eqref{bic} gives
\begin{equation}\label{hall}
           |I|+2\le \odd(G-N_G(I))+2\le |N_G(I)|.
\end{equation}

Let $H$ be a matching covered graph of order at least four. By
Theorem~\ref{barriers}\textup{(iii)}, each vertex of degree two has
two distinct neighbors. To \emph{bicontract} such a vertex is to
contract it and its two neighbors to a single vertex. The \emph{retract}
$\widehat H$ of $H$ is obtained by successively bicontracting vertices
of degree two until the graph has order two or has no vertex of
degree two. Degrees count parallel edges with their multiplicities.

\begin{proposition}\label{retract}
\src{LM}Bicontracting a vertex of degree two in a matching covered
graph of order at least four gives a matching covered graph. Up to
isomorphism, the retract is independent of the order in which the
bicontractions are performed.
\end{proposition}

An edge $f$ of a brick $G$ is \emph{thin} if $G-f$ is matching
covered and $\widehat{G-f}$ is a brick. A thin edge of a simple brick
is \emph{strictly thin} if $\widehat{G-f}$ is simple. We use the
following form of the strictly thin edge theorem of Norine and Thomas.

\begin{theorem}\label{nt}
\src{LCKM}Every simple brick other than an odd wheel, a prism over
an odd cycle, a M\"obius ladder of order divisible by four, a staircase,
a truncated biwheel or the Petersen graph has a strictly thin edge.
\end{theorem}

The prisms, M\"obius ladders, staircases and the Petersen graph in
Theorem~\ref{nt} are cubic. Only the hubs of odd wheels and truncated
biwheels can be noncubic~\cite[Section~1.4.5]{LCKM}. Thus a simple
brick with at least three noncubic vertices has a strictly thin edge.

Suppose that $H$ is not an even cycle. Following Lucchesi and
Murty~\cite[Section~11.5]{LM}, we call a vertex of degree at least
three a \emph{branch vertex} of $H$. A \emph{lobe} of $H$ is a path
whose ends are distinct branch vertices and whose internal vertices,
if any, have degree two in $H$. Thus, the lobes partition
$E(H)$ and are internally disjoint. A lobe is odd or even
according to the parity of its length, that is the number of edges on the lobe.

For a lobe $P$ of $H$, let $H-P$ denote the graph obtained from $H$ by deleting
the edges and internal vertices of $P$ and retaining its ends. Let $T$
be the union of the even lobes of $H$, with the remaining branch vertices
included as isolated vertices.

\begin{theorem}\label{lobes}
\src{LM}Let $H$ be a matching covered graph of order at least four
other than an even cycle, and let $T$ be as above.
\begin{enumerate}
\item[\textup{(i)}] $T$ is a forest. The branch vertices in each
component of $T$ form a barrier of $H$. Each odd lobe joins two
distinct components of $T$.
\item[\textup{(ii)}] Up to isomorphism, $\widehat H$ is obtained by
contracting each component of $T$ to a vertex and replacing each odd
lobe by a single edge.
\item[\textup{(iii)}] Let $P$ be an odd lobe of $H$ and $f$ its
corresponding edge in $\widehat H$. Then $H-P$ is matching covered if
and only if $\widehat H-f$ is matching covered.
\end{enumerate}
\end{theorem}

\section{The choice of an edge}\label{sec:choice}

Let $G$ be a simple brick such that $S=\Vb(G)$ is independent, and
let $U=V(G)\setminus S$. We wish to find an edge of $G[U]$ whose
deletion leaves a brick. To this end, consider a spanning subgraph
$G_0$ of $G$ such that
\begin{equation}\label{L}
           G_0=H\disj M,\qquad E(G[U])\subseteq E(G_0),
\end{equation}
where $H$ is matching covered, $H_0=\widehat H$ is a simple brick, and
$M$ is a perfect matching of $G-V(H)$. Here $\disj$ denotes vertex-disjoint union
and $M$ is regarded as a graph on its ends. We may take $H=G$ and
$M=\varnothing$. We show that $H_0$ has a strictly thin edge for
every such $G_0$.

We use the following notation whenever $H$ is a matching covered
graph whose retract $H_0$ is a simple brick. Then $H$ has order at
least four and is not an even cycle, whose retract has order two. For $v\in V(H_0)$ let
$T_v$ be the component of $T$ in Theorem~\ref{lobes} corresponding
to $v$, and let $A_v$ be the set of branch vertices of $H$ in $T_v$.
Let $H_1$ be obtained from $H$ by replacing each lobe by an edge
joining its ends. Thus $V(H_1)$ consists of the branch vertices of $H$,
and $d_{H_1}(a)=d_H(a)$ for $a\in V(H_1)$. By Theorem~\ref{lobes},
$H_1[A_v]$ is a tree for each $v\in V(H_0)$, and contracting all these
trees gives $H_0$. Since $H_0$ is simple, there is at most one edge
between any two trees, and $H_1$ is simple.

Let $Z\subseteq A_v$ induce a subtree of $H_1[A_v]$ on $k$ vertices.
Since this tree has $k-1$ edges,
\begin{equation}\label{groups}
    |\cut_{H_1}(Z)|=\sum_{a\in Z}d_{H_1}(a)-2(k-1)\ge k+2.
\end{equation}
In particular, $d_{H_0}(v)=|\cut_{H_1}(A_v)|\ge |A_v|+2$. If $v$ is cubic
in $H_0$, then $A_v$ consists of just one vertex, which is cubic in $H$.

\begin{lemma}\label{three}
Let $G,S,U,G_0,H,M$ and $H_0$ be as in~\eqref{L}. Let $s=|S|$, $u=|U|$
and $n=|V(H_0)|$. Let $d$ be the number of vertices of $S$ of degree
two in $H$. Then
\[
               n\le s+u-2d,\qquad 2|E(H_0)|\ge 3n+u.
\]
Moreover, $H_0[\Vb(H_0)]$ has a vertex cover of size at most $d$.
Consequently, $H_0$ has at least three noncubic vertices.
\end{lemma}
\begin{proof}
Let $d'$ be the number of vertices of $U$ of degree two in $H$ and
let $j$ be the number of even lobes of $H$. On each lobe, pair
consecutive internal vertices starting at one end. This leaves one
unpaired vertex on each even lobe and none on an odd lobe. Since $S$
is independent, each pair contains at most one vertex of $S$. Thus
$d\le d'+j$.

Let $a$ and $b$ be the numbers of edges of $M$ with one end in $S$
and with both ends in $U$, respectively. Passing from $H$ to $H_1$
removes $d+d'$ vertices and the same number of edges. Contracting
the trees $H_1[A_v]$ removes another $j$ vertices and $j$ edges. Hence
\begin{equation}\label{novb}
   n=s+u-2(a+b)-d-d'-j\le s+u-2d.
\end{equation}
By~\eqref{L}, every edge of $G$ outside $G_0$ joins $S$ to $U$.
Counting these edges at their ends in $S$ gives $d+2a$, since a
vertex of $S$ has degree two or three in $H$, or degree one in $M$.
It follows that
\[
   |E(H_0)|=|E(G)|-(d+2a)-(a+b)-(d+d'+j).
\]
Since $2|E(G)|\ge 3s+4u$ and $d\le d'+j$, we obtain
\[
      2|E(H_0)|-3n=2|E(G)|-3(s+u)+4b+d'+j-d\ge u.
\]

Recall that for each cubic vertex $v$ of $H_0$, the set $A_v$
consists of a single vertex, say $a_v$, of $H$.
Let $Z$ be the set of cubic vertices $v$ of $H_0$ such that $a_v\in U$. Count the $d+2a$ edges of
$G$ outside $G_0$ at their ends in $U$. Each of the $a+2b$ vertices
of $U$ covered by $M$ is incident with at least three such edges,
each of the $d'$ vertices of degree two in $H$ with at least two,
and the vertex of $A_v$ for each $v\in Z$ with at least one. Thus
\begin{equation}\label{noe}
           3(a+2b)+2d'+|Z|\le d+2a.
\end{equation}
Each edge of $H_0[\Vb(H_0)]$ with neither end in $Z$ corresponds to
an odd lobe of $H$ with both ends in $S$. Such a lobe has an
internal vertex in $U$, since its ends are nonadjacent in $G$.
The internal vertices of different lobes are distinct. Thus there
are at most $d'$ such edges. Adding one end of each to $Z$ gives
a vertex cover of size at most $|Z|+d'\le d$ by~\eqref{noe}.

Suppose that $H_0$ has at most two noncubic vertices. Choose two
distinct vertices $v,w$ of $H_0$ so that every vertex of
$H_0-\{v,w\}$ is cubic in $H_0$. As $H_0$ is a brick, $H_0-\{v,w\}$ is
connected and has a perfect matching. The vertex cover just found
meets each edge of this matching. Hence $(n-2)/2\le d$, that is,
$n\le 2d+2$. Also, $u\ge s+2$ by~\eqref{hall} if $s>0$, and by
$|V(G)|\ge4$ if $s=0$. By~\eqref{novb},
\[
           2n\le (2d+2)+(s+u-2d)=s+u+2\le 2u,
\]
that is, $n \le u$.

Since $H_0-\{v,w\}$ is connected, it has at least $n-3$ edges. Thus
at most $3(n-2)-2(n-3)=n$ edges join $\{v,w\}$ to the remaining
vertices. Since $H_0$ is simple, $d_{H_0}(v)+d_{H_0}(w)\le n+2$. Hence
\[
     u\le 2|E(H_0)|-3n=d_{H_0}(v)+d_{H_0}(w)-6\le n-4,
\]
contrary to $n\le u$.
\end{proof}

\begin{lemma}\label{deletepath}
Let $H$ be a matching covered graph whose retract $H_0$ is a simple
brick. Let $P$ be the odd lobe of $H$ corresponding to a strictly thin
edge $f$ of $H_0$. Then $H-P$ is matching covered and
$\widehat{H-P}\cong\widehat{H_0-f}$.
\end{lemma}
\begin{proof}
Since $H_0-f$ is matching covered, so is $H-P$ by
Theorem~\ref{lobes}\textup{(iii)}. We show that $H_0-f$ can be
obtained from $H-P$ by bicontractions.

The internal vertices of the other lobes of $H$ still have degree
two in $H-P$. Bicontracting the first internal vertex of such a
lobe of length at least three shortens it by two. Thus we can shorten
the remaining odd lobes to edges and the even lobes to paths of
length two. The latter paths correspond to the edges
of the trees $H_1[A_v]$. Bicontracting their middle vertices contracts
each of these trees to one vertex. At each step the two ends of the
next path are still distinct, since the edges of a tree contain no
cycle. The odd lobes other than $P$ now give exactly the edges of
$H_0-f$. In particular, even if an end of $P$ has degree two in $H-P$,
we need not bicontract it in obtaining $H_0-f$. Continuing from $H_0-f$
to its retract gives the result by Proposition~\ref{retract}.
\end{proof}

Number the edges of a path starting with $1$ at one end. On an odd
path the parity of the position of an edge is independent of the
choice of the end.

\begin{proposition}\label{select}
Choose $G_0$ in~\eqref{L} with $|E(H)|$ minimum. Then $H_0$ has a
strictly thin edge. The odd lobe of $H$ corresponding to any such
edge has an edge of $G[U]$ in an odd position.
\end{proposition}
\begin{proof}
By Lemma~\ref{three} and Theorem~\ref{nt}, $H_0$ has a strictly thin
edge. Let $f$ be any such edge and let $P=p_0p_1\ldots p_{2k+1}$ be
the corresponding odd lobe of $H$. The edges in even positions form
a matching
\[
                 M_P=\{p_{2i-1}p_{2i}:1\le i\le k\}
\]
covering precisely the internal vertices of $P$. If $k=0$, then
$M_P=\varnothing$. By Lemma~\ref{deletepath}, $H-P$ is matching
covered and its retract is a simple brick. Also $M\cup M_P$ is a
perfect matching of $G-V(H-P)$. Replacing $H$ by $H-P$ and $M$
by $M\cup M_P$ deletes from $G_0$ precisely the edges in odd positions
on $P$. If none of these edges belonged to $G[U]$, the new spanning
subgraph would satisfy~\eqref{L}, contrary to the choice of $G_0$.
\end{proof}

\section{Barriers and vertex cuts}\label{sec:forest}

Throughout this section $H$ is a matching covered graph whose retract
$H_0$ is a simple brick. We use $H_1$, $T_v$ and $A_v$ as defined in
Section~\ref{sec:choice}. We first determine where the vertices of a
maximal barrier of $H$ can lie. We need two facts about connectivity.

\begin{proposition}\label{conn}
\src{BM}Let $k\ge1$. A $k$-connected graph remains connected after
the deletion of fewer than $k$ edges. Let $G$ be a simple
$3$-connected graph and $v$ a vertex of degree at least four in $G$.
If $v$ is replaced by two adjacent vertices and the edges incident
with $v$ are distributed between them so that each receives at least
two, then the resulting graph is $3$-connected.
\end{proposition}

\begin{lemma}\label{branch}
The graph $H_1$ is $3$-connected. For every $v\in V(H_0)$, $H_1-A_v$ is
connected and has no cut edge.
\end{lemma}
\begin{proof}
Obtain $H_1$ from $H_0$ by reversing the contractions of the edges of
the trees $H_1[A_v]$, one at a time. At any stage each vertex represents
a subtree of some $H_1[A_v]$. The graph is simple throughout, since each
$H_1[A_v]$ is a tree and at most one edge joins any two of the trees.
By~\eqref{groups}, each subtree represents a vertex of degree at
least three. Hence, on reversing a contraction, each of the two
resulting vertices receives at least two of the original incident
edges. By Proposition~\ref{conn}, $H_1$ is $3$-connected.

Fix $v\in V(H_0)$. Since $H_0-v$ is $2$-connected, it is connected and
has no cut edge by Proposition~\ref{conn}. Replacing the vertices
of $H_0-v$ by the corresponding trees shows that $H_1-A_v$ is connected
and that no edge joining two of these trees is a cut edge.

Let $ab$ be an edge of $H_1[A_w]$ for some $w\ne v$. For either
component of $H_1[A_w]-ab$, let $Z$ be its vertex set. By~\eqref{groups},
at least three edges leave $Z$ in $H_1$. Only $ab$ goes to
$A_w\setminus Z$, and at most one edge goes to $A_v$. Thus each
of the two components has a neighbor in $H_1-(A_v\cup A_w)$. This
last graph is connected since $H_0-\{v,w\}$ is connected. Hence $ab$
is not a cut edge of $H_1-A_v$.
\end{proof}

For $v\in V(H_0)$ let $T_v^+$ be obtained from $T_v$ by adjoining
$P-b$ for each odd lobe $P$ with one end in $T_v$ and the other
end $b$ outside $T_v$. Each of the added paths meets $T_v$ only
at its initial vertex, and any two of these paths are disjoint
outside $T_v$. No odd lobe joins two
vertices of $T_v$. Thus $T_v^+$ is an induced tree in $H$, and
$H-V(T_v^+)$ is a subdivision of $H_1-A_v$.

\begin{lemma}\label{location}
Let $Y$ be a maximal barrier of $H$.
\begin{enumerate}
\item[\textup{(i)}] If $Y$ contains no branch vertex of $H$, then all
vertices of $Y$ are internal vertices of the same lobe.
\item[\textup{(ii)}] If $Y$ contains a branch vertex of $H$, then
$A_v\subseteq Y\subseteq V(T_v^+)$ for some $v\in V(H_0)$.
\end{enumerate}
\end{lemma}
\begin{proof}
Let $Z$ be a barrier of $H$ and let $z\in Z$ have degree two in
$H$. We first show that $Z'=Z\setminus\{z\}$ is also a barrier.
Deleting $z$ from $H-Z'$ replaces one component by at most two.
The change in the number of odd components is odd, since the order
decreases by one. Thus the increase is at most one. By Theorem~\ref{tutte},
\[
       |Z'|=\odd(H-Z)-1\le\odd(H-Z')\le |Z'|.
\]

Suppose first that all vertices of $Y$ have degree two. If two of
them, say $a,b$, lie on distinct lobes, then $\{a,b\}$ is a barrier
by the preceding observation. By Lemma~\ref{branch} and
Proposition~\ref{conn}, deleting the corresponding two edges of
$H_1$ leaves a connected graph. Each remaining part of the two lobes
contains a branch vertex. Thus $H-\{a,b\}$ is connected and of even
order, contrary to $\odd(H-\{a,b\})=2$. This proves \textup{(i)}.

Now suppose that $Y$ contains a branch vertex. Each $A_v$ is a
barrier by Theorem~\ref{lobes}\textup{(i)} and hence is contained in
a maximal barrier. By Theorem~\ref{barriers}\textup{(iii)}, if $Y$
meets $A_v$, then $A_v\subseteq Y$. Let
\[
        I=\{v\in V(H_0):A_v\subseteq Y\},\qquad A=\bigcup_{v\in I}A_v.
\]
Removing the vertices of degree two from $Y$ shows that $A$ is a
barrier of $H$. We count the odd components of $H-A$.

For each $v\in I$, the interiors of the $|A_v|-1$ even lobes of
$T_v$ are components of odd order. An odd lobe with both ends in
$A$ leaves a path of even order or no vertices. The remaining
components of $H-A$ correspond to the components of $H_0-I$. To see
that corresponding components have the same parity, note that
each $T_w$ with $w\notin I$ has odd order, since it is a tree with
an even number of edges. Each odd lobe adds an even number of
internal vertices, also when just one of its ends belongs to $A$.
Thus
\begin{equation}\label{parity}
     |A|=\odd(H-A)=\sum_{v\in I}(|A_v|-1)+\odd(H_0-I).
\end{equation}
It follows that $\odd(H_0-I)=|I|$. Since $I\ne\varnothing$,
\eqref{bic} implies that $I=\{v\}$ for some $v\in V(H_0)$.

Since $H_0-v$ is connected, $H-A_v$ has just one component besides
the $|A_v|-1$ paths in $T_v-A_v$. By~\eqref{parity}, this component
has odd order. It consists of $H-V(T_v^+)$ with the interiors of
the odd lobes incident with $T_v$ attached at their other ends.

Suppose that $z\in Y\setminus V(T_v^+)$. Then $z$ is an internal
vertex of the lobe in $H-V(T_v^+)$ corresponding to an edge of
$H_1-A_v$. By
Lemma~\ref{branch}, this edge is not a cut edge. Hence deleting $z$
leaves the subdivision connected, and all the paths attached to it
remain attached. The odd component just described becomes a connected
graph of even order. Consequently,
\[
          \odd(H-(A_v\cup\{z\}))=|A_v|-1,
\]
whereas $A_v\cup\{z\}$ is a barrier by the first paragraph of the
proof, giving a contradiction. This proves \textup{(ii)}.
\end{proof}

We shall count the edges incident with the vertices in all but one
component of $H-X$. These include the edges from those components
to $X$.

\begin{lemma}\label{local}
Let $H$ be a matching covered graph whose retract is a simple brick.
Let $X\subseteq V(H)$ be a barrier of $H$ or a set of at most two
vertices. Then $H-X$ has a component $C$ such that the edges of $H$
with at least one end in $V(H)\setminus(X\cup V(C))$ form a forest.
\end{lemma}
\begin{proof}
Suppose first that $X$ is a barrier. Let $Y$ be a maximal barrier
containing $X$. If $Y$ contains no branch vertex, then by
Lemma~\ref{location}\textup{(i)}, $Y$ lies in the interior of a
lobe $P$. The graph $H-P$ is connected, since the edge of $H_1$
corresponding to $P$ is not a cut edge by Lemma~\ref{branch} and
Proposition~\ref{conn}. Take $C$ to be the component of $H-X$
containing $H-P$. All the edges in question lie on $P$.

If $Y$ contains a branch vertex, then $X\subseteq Y\subseteq V(T_v^+)$
for some $v$ by Lemma~\ref{location}\textup{(ii)}. By Lemma~\ref{branch},
$H-V(T_v^+)$ is connected. Let $C$ be the component of $H-X$
containing it. Each vertex outside $X\cup V(C)$ lies in $T_v^+$
and has no neighbor in $C$. Hence all the edges in question belong
to the induced tree $T_v^+$.

Suppose now that $|X|\le2$, and let $p$ be the number of branch
vertices in $X$. Deleting these $p$ vertices from $H_1$ leaves a
$(3-p)$-connected graph by Lemma~\ref{branch}. At most $2-p$ of
its edges correspond to lobes having an internal vertex in $X$.
By Proposition~\ref{conn}, deleting these edges leaves a connected
graph. Thus all branch vertices outside $X$ lie in one component
$C$ of $H-X$. If $H-X$ is connected, there is
nothing to prove. Otherwise, each component different from $C$ lies
strictly between two vertices of $X$ on a lobe. Since the lobes are
internally disjoint and $H_1$ is simple, only one lobe can contain
both vertices of $X$. All the edges in question lie on the segment
between them.
\end{proof}

\section{Deleting the selected edge}\label{sec:delete}

Let $G$ be a simple brick such that $S=\Vb(G)$ is independent.
Let $U=V(G)\setminus S$, and let $G_0,H,M$ and $H_0$ be as
in~\eqref{L}. Let $P$ be the odd lobe of $H$ corresponding to a
strictly thin edge of $H_0$. Suppose that $e=xy$ is an edge of $G[U]$
in an odd position on $P$. By Proposition~\ref{select}, such a choice
of $P$ and $e$ is possible when $|E(H)|$ is minimum. We shall not
need this minimality in the present section.

\begin{figure}[htbp]
\centering
\begin{tikzpicture}[x=.58cm,y=.61cm,line cap=round,
     pt/.style={circle,draw,fill=white,inner sep=1.6pt},
     endpt/.style={circle,fill=black,inner sep=1.9pt}]
\foreach \shift/\name in {0/A,13/G_0'} {
  \begin{scope}[xshift=\shift*.58cm]
   \draw[fill=black!6,draw=black!70,rounded corners=5pt]
    (0,0)--(.8,-.9)--(8.2,-.9)--(9,0)--(9.45,-2.2)--(-.45,-2.2)--cycle;
   \node at (4.5,-1.55) {$H'$};
   \node at (4.5,-2.77) {$\name$};
   \foreach \i in {1,3,5,7} \draw[line width=1.7pt] (\i,0)--(\i+1,0);
   \ifnum\shift>0
      \foreach \i in {0,2,6,8} \draw (\i,0)--(\i+1,0);
   \fi
   \foreach \i in {1,...,8} \node[pt] at (\i,0) {};
   \node[endpt] at (0,0) {};
   \node[endpt] at (9,0) {};
   \node[above] at (4,.08) {$x$};
   \node[above] at (5,.08) {$y$};
  \end{scope}
}
\end{tikzpicture}
\caption{The fifth edge $xy$ of a lobe of length nine has been
deleted. The heavy edges form $M_P$. The matching $M$ is omitted
in both drawings.}
\label{fig:two}
\end{figure}
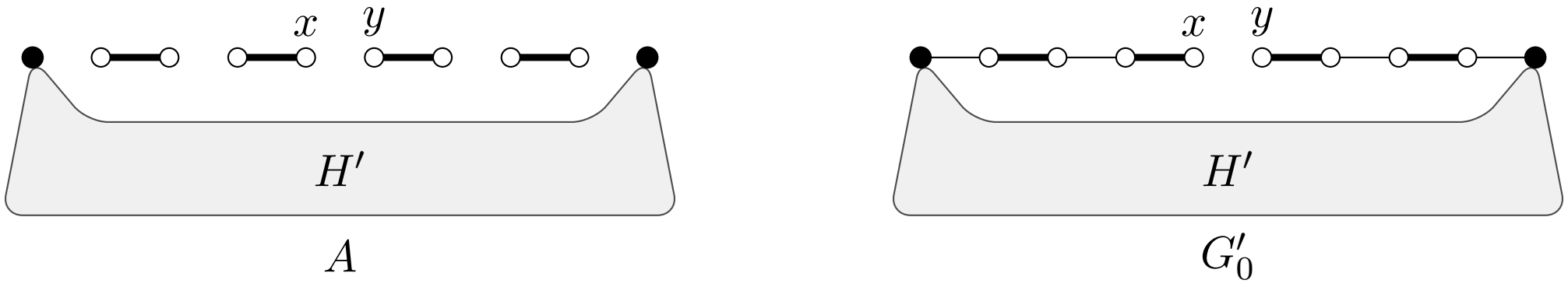

Let $G'=G-e$ and $H'=H-P$. Let $M_P$ consist of the edges in
even positions on $P$. We use two spanning subgraphs of $G'$,
\[
           A=H'\disj M_P\disj M\qquad\text{and}\qquad G_0'=G_0-e.
\]
By Lemma~\ref{deletepath}, $H'$ is matching covered and its
retract is a simple brick. Hence $A$ has a perfect matching. Since
$A\subseteq G_0'\subseteq G'$, so does $G'$. The graph $G_0'$ consists of
$H'$, the two even paths of $P-e$ attached to $H'$ at the ends
of $P$, and the disjoint matching $M$ (see Figure~\ref{fig:two}).
Either path may have length zero. By~\eqref{L}, $G_0'$ contains every
edge of $G'[U]$.

We use $A$ to restrict a barrier of $G'$ to $H'$ and $G_0'$ to count
edges. Throughout, $S$ and $U$ refer to degrees in $G$.

\begin{lemma}\label{count}
Let $G'=G-xy$ be as above. Suppose that $W\subseteq V(G')$ separates
$x$ and $y$ in $G'$ and that either $|W|=2$ or $W$ is a barrier of
$G'$. Then there is a component $C$ of $G'-W$ with the following
property. Let $R=V(G')\setminus(W\cup V(C))$ and
\[
  h=|R\cap U|,\quad c=|R\cap S|,\quad i=|R\cap\{x,y\}|,\quad
  w=|W|,\quad a=|W\cap U|.
\]
Then $G'[R\cap U]$ is a forest and
\begin{equation}\label{budget}
          (h-i)+(h-c)+|\cut_{G'}(R)|+2a\le 4w-2.
\end{equation}
\end{lemma}
\begin{proof}
Let $X=W\cap V(H')$. If $|W|=2$, then $|X|\le2$.
Suppose that $W$ is a barrier of $G'$. Deleting edges cannot decrease
the number of odd components. Since $A$ has a perfect matching, by
Theorem~\ref{tutte},
\[
             |W|=\odd(G'-W)\le\odd(A-W)\le |W|.
\]
For each component $A'$ of $A$, let $W'=W\cap V(A')$. By Theorem~\ref{tutte} again, $\odd(A'-W')\le |W'|$. Equality in the sum forces
equality for every $A'$. In particular, $X$ is a barrier of $H'$.

Apply Lemma~\ref{local} to $H'$ and $X$, and let $C_0$ be the
component of $H'-X$ given by that lemma. Take $C$ to be the
component of $G'-W$ containing $C_0$ and define $R$ as in the
statement. Since $x$ and $y$ lie in different components of $G'-W$,
we have $h\ge i\ge1$. Every edge of $G'$ leaving $R$ goes to $W$.

Let $K$ be the graph on $R\cup W$ consisting of the edges of $G_0'$
with at least one end in $R$. The edges of $K$ in $H'$ form a
forest by Lemma~\ref{local}, since $R\cap V(H')$ is disjoint from
$X\cup V(C_0)$. Adding edges of the two paths attached to $H'$
and of the disjoint matching $M$ cannot create a cycle. Thus $K$
is a forest. Since $G'[U]\subseteq G_0'$, $G'[R\cap U]$ is a subgraph
of $K$ and hence is also a forest.

Let $\ell$ be the number of vertices of $S\cap(R\cup W)$ covered
by $M$. These $\ell$ vertices belong to distinct components of
$K$, since each edge of $M$ is a component of $G_0'$ and $S$ is
independent. An end of $e$ in $R$ belongs to a further component,
as it lies on $P$. Counting isolated vertices as components, we get
\[
                 |E(K)|\le h+c+w-\ell-1.
\]
Each edge of $G'$ outside $G_0'$ joins $S$ to $U$. If it meets $R$,
its end in $S$ is one of the $c+w-a$ vertices of $S\cap(R\cup W)$.
Of these, the $\ell$ vertices covered by $M$ each have degree one
in $G_0$. The others have degree at least two in $G_0$. Since $x,y\in U$,
at most $2\ell+(c+w-a-\ell)$ edges of $G'$ outside $G_0'$ meet $R$.
Hence
\begin{align*}
   |E(G'[R])|+|\cut_{G'}(R)|
      &\le |E(K)|+c+w-a+\ell\\
      &\le h+2c+2w-a-1.
\end{align*}
On passing from $G$ to $G'$, exactly $i$ vertices of $R$ lose one
incident edge each. Counting edge ends at the vertices of $R$ gives
\[
   4h+3c-i\le\sum_{v\in R}d_{G'}(v)
       =2|E(G'[R])|+|\cut_{G'}(R)|.
\]
Combining these two inequalities gives~\eqref{budget}.
\end{proof}

\begin{proposition}\label{test}
Let $G$ be a simple brick with $\Vb(G)$ independent, and let $G_0,H,M$
and $H_0$ satisfy~\eqref{L}. Suppose that $xy\in E(G[U])$ is in an
odd position on the odd lobe of $H$ corresponding to a strictly thin
edge of $H_0$. Then $G'=G-xy$ is $3$-connected and has a perfect
matching. If $G'$ is not bicritical,
then $G'$ has a unique nontrivial barrier $W$. Moreover,
\[
           N_{G'}(x)=N_{G'}(y)=W,\qquad |W|=3,\qquad |W\cap S|\ge2,
\]
and the components of $G'-W$ are the isolated vertices $x,y$ and
one further factor-critical component.
\end{proposition}
\begin{proof}
We have already seen that $G'$ has a perfect matching.
For each vertex $v$, $G-v$ is $2$-connected. Thus $G'-v$ is connected by
Proposition~\ref{conn}, and $G'$ is $2$-connected. Suppose that $W$
is a two-vertex cut of $G'$. Since $G-W$ is connected, $G'-W$ has
exactly two components, one containing $x$ and the other containing
$y$.

Choose $C$ as in Lemma~\ref{count} and use the notation of that
lemma. Then $w=2$, $i=1$ and $R$ is the vertex set of the other
component. Let $p=|\cut_{G'}(R)|$, and let $t$ be the number of these
$p$ edges with an end in $R\cap S$. Exactly $3c-t$ edges join
$R\cap S$ to $R\cap U$, since $S$ is independent. Also $G'[R\cap U]$
is a forest on $h\ge1$ vertices. Counting edge ends in $R\cap U$,
we obtain
\[
    4h-1\le\sum_{v\in R\cap U}d_{G'}(v)
           \le 2(h-1)+(3c-t)+(p-t).
\]
Thus $p\ge 2h-3c+2t+1$. Substitution in~\eqref{budget} gives
\begin{equation}\label{cut}
                     2(h-c)+a+t\le3.
\end{equation}
If $c=0$, then $h\ge2$, since $G'$ is simple, $\delta(G')\ge3$
and $|W|=2$. If $c>0$, all neighbors in $G$ of $R\cap S$ lie in
$R\cap U$ or $W\cap U$, since $x,y\in U$. At most $t$ of them
lie in $W\cap U$. By~\eqref{hall},
\[
              c+2\le |N_G(R\cap S)|\le h+\min\{a,t\}.
\]
In either case $h-c+a\ge2$ and $h-c+t\ge2$. Adding these two
inequalities contradicts~\eqref{cut}. Thus $G'$ is $3$-connected.

Suppose now that $G'$ is not bicritical. Then $G'$ has a nontrivial
barrier by Theorem~\ref{barriers}\textup{(i)}. For any such barrier $Z$ we have
$\odd(G'-Z)=|Z|$ and, by~\eqref{bic}, $\odd(G-Z)\le |Z|-2$.
Adding $xy$ can decrease the number of odd
components only by joining two odd components. Hence
\begin{equation}\label{separate}
    x\text{ and }y\text{ lie in distinct odd components of }G'-Z.
\end{equation}

Let $W$ be a maximal nontrivial barrier of $G'$ and let $w=|W|$.
By Theorem~\ref{barriers}\textup{(ii)}, $G'-W$ has $w$ components,
all factor-critical. Each has at least three neighbors in $W$ by
$3$-connectivity, so $w\ge3$. By~\eqref{separate}, we may again
apply Lemma~\ref{count}. With the notation of that lemma, let
$\mathcal D$ be the set of $w-1$ components of $G'-W$ in $R$. For each
$K\in\mathcal D$ let $h_K=|V(K)\cap U|$ and
$c_K=|V(K)\cap S|$.
Since $|\cut_{G'}(R)|\ge3(w-1)$ and
$h-c=\sum_{K\in\mathcal D}(h_K-c_K)$, \eqref{budget} gives
\begin{equation}\label{gap}
       (h-i)+2a+\sum_{K\in\mathcal D}(h_K-c_K-1)\le2.
\end{equation}

If $h_K>0$, delete a vertex of $K$ in $U$. A perfect matching
of the remaining graph matches each vertex of $K$ in $S$ to a
vertex in $U$. Thus $h_K\ge c_K+1$. If $h_K=0$, then
$K$ is a single vertex of $S$ and its summand in~\eqref{gap} is
$-2$. Let $I$ be the set of these single vertices. Since $h\ge i$,
\eqref{gap} implies that $a\le |I|+1$. If $I\ne\varnothing$, then
$N_G(I)\subseteq W\cap U$, contrary to~\eqref{hall}. Hence
$I=\varnothing$ and $a\le1$.

If $a=1$, every term in~\eqref{gap} other than $2a$ vanishes. In
particular, $h=i$, so all vertices of $R\cap U$ are ends of $xy$.
As $x$ and $y$ lie in distinct components, each member
of $\mathcal D$ contains exactly one vertex of $U$ and hence none
of $S$.

Suppose now that $W\subseteq S$, that is, $a=0$. If some
$K\in\mathcal D$ has more than one vertex, then
$h_K-c_K\ge3$. Indeed, this holds when $c_K=0$ since
$K$ has odd order. If $c_K>0$, then all neighbors in $G$ of
$V(K)\cap S$ lie in $V(K)\cap U$, since $W\subseteq S$ and $x,y\in U$. By~\eqref{hall},
$h_K-c_K\ge2$, and this difference is odd. Thus
$h_K\ge3$ and $h_K-c_K-1\ge2$. Since $K$ contains at
most one end of $xy$, we also have $h-i\ge h_K-1\ge2$,
contrary to~\eqref{gap}. Hence every member of $\mathcal D$ is a
single vertex of $U$. Since $W$ consists of $w$ independent cubic
vertices, exactly $3w$ edges join $W$ to the $w$ components of
$G'-W$. Each component is incident with at least three of these
edges and hence exactly three. Thus each vertex of $R$ has degree
three in $G'$ and at least four in $G$, so it is an end of $xy$.

In either case $R$ consists of $w-1\ge2$ isolated vertices of
$G'-W$, each an end of $xy$. Therefore $R=\{x,y\}$, $w=3$ and
$|W\cap S|=w-a\ge2$. Since $G'$ is simple and $\delta(G')\ge3$,
$N_{G'}(x)=N_{G'}(y)=W$. By~\eqref{separate}, every nontrivial barrier
of $G'$ separates $x$ and $y$ and hence contains every common
neighbor of $x$ and $y$. Thus it contains $W$ and equals $W$ by
the maximality of $W$.
\end{proof}

\section{Proof of Theorem~\ref{main}}\label{sec:proof}

In the exceptional case of Proposition~\ref{test}, the ends of $xy$
have three common neighbors in $G$. We first consider the case in
which one of these neighbors is noncubic.

\begin{lemma}\label{swap}
Let $x,y$ be adjacent vertices of a simple brick $G$ such that
$N_G(x)\setminus\{y\}=N_G(y)\setminus\{x\}$. If a common neighbor
$r$ of $x$ and $y$ has degree at least four, then $G-xr$ is a brick.
\end{lemma}
\begin{proof}
Let $K=G-xr$. Suppose that $K-Z$ is disconnected for some
$Z\subseteq V(K)$ with $|Z|\le2$. Since $G-Z$ is connected,
$x$ and $r$ belong to distinct components of $K-Z$. The path
$xyr$ in $K$ implies that $y\in Z$. Let $C$ be the component of
$K-Z$ containing $r$. No vertex of $C-r$ is adjacent to $y$ in
$G$, since such a vertex would also be adjacent to $x$ in $K$.
Thus, if $C-r$ were nonempty, deleting $(Z\setminus\{y\})\cup\{r\}$
from $G$ would separate $C-r$ from $x$, a contradiction. Hence
$V(C)=\{r\}$, so $N_G(r)\subseteq Z\cup\{x\}$, contrary to
$d_G(r)\ge4$. This proves that $K$ is $3$-connected.

The graph $K$ has a perfect matching, since $G$ has one containing
$xy$. Let $a,b$ be distinct vertices of $K$ other than $y$. Take
a perfect matching of $G-\{a,b\}$. If it contains $xr$, let $ys$
be its edge incident with $y$. Then $xs\in E(K)$ by the hypothesis
on $x,y$. Replacing $xr$ and $ys$ by $yr$ and $xs$ gives a perfect
matching of $K-\{a,b\}$. Thus $K-\{a,b\}$ has a perfect matching
whenever $y\notin\{a,b\}$. By Theorem~\ref{barriers}\textup{(i)},
a nontrivial barrier of $K$ could therefore contain only $y$ and
one other vertex. Deleting such a barrier would leave two odd
components, contrary to $3$-connectivity. By the same theorem,
$K$ is bicritical.
\end{proof}

\begin{figure}[htbp]
\centering
\begin{tikzpicture}[x=1cm,y=1cm,line cap=round,line join=round,
  pt/.style={circle,fill=black,inner sep=1.85pt},
  old/.style={circle,draw,fill=white,inner sep=1.7pt}]
  \draw (-1.7,0)--(0,1.18) (-1.7,0)--(0,0) (-1.7,0)--(0,-1.18);
  \node[pt,label=left:$v$] at (-1.7,0) {};
  \foreach \j/\yy in {1/1.18,2/0,3/-1.18}
     \node[old,label=right:$t_{\j}$] at (0,\yy) {};
  \draw[->,thick] (1.1,0)--(2.45,0);
  \begin{scope}[xshift=5.85cm]
    \coordinate (x) at (0,1.38);
    \coordinate (y) at (0,-1.38);
    \draw (x)--(y);
    \foreach \a/\b in {-1.53/-2.64,1.53/2.59,3.94/5.05} {
      \draw (x)--(\a,0)--(y) (\a,0)--(\b,0);
    }
    \node[pt,label=above:$x$] at (x) {};
    \node[pt,label=below:$y$] at (y) {};
    \node[pt,label=right:$w_1$] at (-1.53,0) {};
    \node[pt,label=left:$w_2$] at (1.53,0) {};
    \node[pt,label=below:$w_3$] at (3.94,0) {};
    \node[old,label=above:$t_1$] at (-2.64,0) {};
    \node[old] at (2.59,0) {};
    \node at (2.44,.265) {$t_2$};
    \node[old,label=above:$t_3$] at (5.05,0) {};
  \end{scope}
\end{tikzpicture}
\caption{Replacing a cubic vertex. $t_1,t_2,t_3$ denote the
same three vertices in both drawings. The edges of $Q-v$ are omitted.}
\label{fig:replacement}
\end{figure}
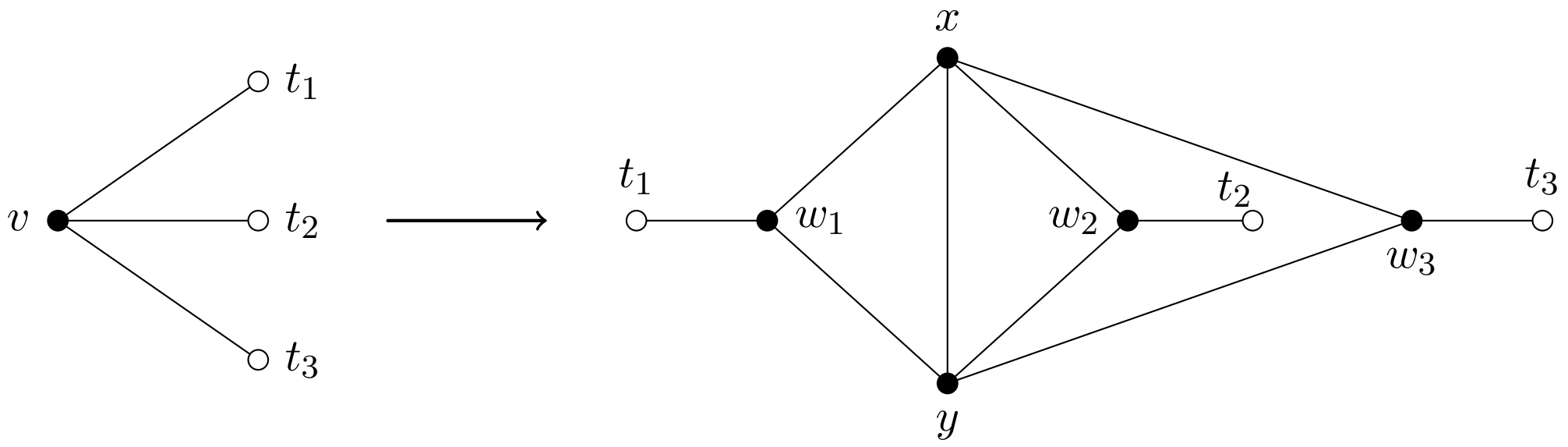

Let $v$ be a cubic vertex of a simple graph $Q$ with neighbors
$t_1,t_2,t_3$. Let $G$ be obtained from $Q$ by deleting $v$, adding
five new vertices $x,y,w_1,w_2,w_3$ and the edge $xy$, and joining
$w_j$ to $x,y$ and $t_j$ for $1\le j\le3$. Let $W=\{w_1,w_2,w_3\}$.
The operation is illustrated in Figure~\ref{fig:replacement}.

\begin{lemma}\label{expand}
Let $Q,v,G,x,y$ and $W$ be as above.
\begin{enumerate}
\item[\textup{(i)}] If $Q$ is a brick, then $G$ is a simple brick.
\item[\textup{(ii)}] Suppose that $G$ is a brick and $G-xy$ has a
perfect matching. If $W$ is the only nontrivial barrier of $G-xy$,
then $Q$ is a brick.
\end{enumerate}
\end{lemma}
\begin{proof}
{\interlinepenalty=10000
Let $O=Q-v$ and $X=W\cup\{x,y\}$. We first prove \textup{(i)}.
Suppose that $Q$ is a brick. By construction, $G$ is simple. Let $Z\subseteq V(G)$ with $|Z|\le2$. If $Z\subseteq V(O)$,
contracting the connected subgraph $G[X]$ in $G-Z$ gives $Q-Z$,
which is connected. Hence $G-Z$ is connected. If $Z$ meets $X$,
then at most one vertex of $O$ is deleted. Since $Q$ is
$3$-connected, the remaining vertices of $O$ induce a connected graph. At least one of the three disjoint edges
$w_jt_j$ survives. Also $G[X\setminus Z]$ is connected unless
$Z=\{x,y\}$. In that case each $w_j$ is still adjacent to $t_j$.
Thus $G$ is $3$-connected.\par}

To prove bicriticality, let $|Z|=2$. Suppose first that
$Z\subseteq V(O)$. Take a perfect matching of $Q-Z$ and let $vt_j$
be its edge incident with $v$. Replace $vt_j$ by $w_jt_j$ and
match the two vertices of $W\setminus\{w_j\}$ to $x$ and $y$.

Suppose next that $Z=\{a,b\}$ with $a\in V(O)$ and $b\in X$.
If $b\in W$, use a perfect matching of $Q-\{v,a\}$ and match the
two vertices of $W\setminus\{b\}$ to $x$ and $y$. If $b\in\{x,y\}$,
choose $j$ so that $t_j\ne a$. A perfect matching of $Q-\{a,t_j\}$
matches $v$ to some $t_k$ with $k\ne j$. Replace $vt_k$ by
$w_jt_j$ and $w_kt_k$, and match the remaining vertex of $W$ to
the remaining vertex of $\{x,y\}$.

Finally, suppose that $Z\subseteq X$. If $Z=\{x,y\}$, a perfect
matching of $Q-\{t_1,t_2\}$ must contain $vt_3$. Replace this edge
by $w_1t_1,w_2t_2,w_3t_3$. Otherwise, choose $w_j\in W\setminus Z$.
The two vertices of $X\setminus(Z\cup\{w_j\})$ are adjacent,
since at least one of them is $x$ or $y$. Their edge, $w_jt_j$
and a perfect matching of $Q-\{v,t_j\}$ give a perfect matching
of $G-Z$. This proves \textup{(i)}.

To prove \textup{(ii)}, let $G'=G-xy$. Since $W$ is a maximal barrier of $G'$,
Theorem~\ref{barriers}\textup{(ii)} implies that $G'-W$ has exactly
three components, all factor-critical. Two of them are the isolated
vertices $x,y$. Thus $O$ is the third component and is factor-critical.

The graph $O$ contains the three distinct vertices $t_1,t_2,t_3$. If $b$ were a cut vertex of $O$, each component
of $O-b$ would have at least two neighbors in $W$. Otherwise $b$
and at most one vertex of $W$ would separate that component from
$x$ in $G$. This would require at least four edges between $O$ and
$W$, whereas there are only three. Thus $O$ is $2$-connected.
For any $Z\subseteq V(O)$ with $|Z|\le2$, the graph $Q-Z$ is
obtained from the connected graph $G-Z$ by contracting $X$ to $v$.
For deletions including $v$, the required connectivity follows from
the $2$-connectivity of $O$. Hence $Q$ is $3$-connected.

For any $a\in V(O)$, $Q-\{v,a\}=O-a$ has a perfect matching.
Let $a,b$ be distinct vertices of $O$. Since $W$ is the only
nontrivial barrier of $G'$, Theorem~\ref{barriers}\textup{(i)} gives
a perfect matching of $G'-\{a,b\}$. In this matching $x$ and $y$
are matched to distinct vertices of $W$. The third vertex $w_j$
of $W$ must be matched to $t_j$. Deleting the two matching edges
at $x,y$ and replacing $w_jt_j$ by $vt_j$ gives a perfect matching
of $Q-\{a,b\}$. Thus $Q$ is bicritical.
\end{proof}

\begin{proof}[Proof of Theorem~\ref{main}]
We proceed by induction on $|V(G)|$. The only simple brick of order
four is $K_4$, whose cubic vertices are not independent. Let $G$ be
a simple brick of order greater than four such that $S=\Vb(G)$ is
independent. Let $U=V(G)\setminus S$.

Choose $G_0$ in~\eqref{L} with $|E(H)|$ minimum. By
Proposition~\ref{select}, there is a strictly thin edge of
$\widehat H$ whose corresponding odd lobe contains an edge $xy$ of
$G[U]$ in an odd position. If $G-xy$ is a brick, the assertion follows.
Otherwise, by Proposition~\ref{test}, $G-xy$ has a perfect matching
and a unique nontrivial barrier $W$ such that
\[
         N_G(x)\setminus\{y\}=N_G(y)\setminus\{x\}=W,\qquad |W|=3.
\]
If $W\cap U\ne\varnothing$, choose $r\in W\cap U$. Then $xr$
has the required property by Lemma~\ref{swap}.

We may therefore assume that $W=\{w_1,w_2,w_3\}\subseteq S$. Let
$O$ be the component of $(G-xy)-W$ other than the isolated vertices
$x,y$. As $S$ is independent, the third neighbor $t_j$ of $w_j$
belongs to $V(O)\cap U$ for $1\le j\le3$. The graph $O$ has odd order.
If $V(O)=\{t_1\}$, then $d_G(t_1)\le3$, contrary to $t_1\in U$.
Thus $|V(O)|\ge3$. If $|\{t_1,t_2,t_3\}|\le2$,
deleting these vertices would separate $W\cup\{x,y\}$ from the
nonempty remainder of $O$, contrary to the $3$-connectivity of $G$.
Thus $t_1,t_2,t_3$ are distinct.

Let $Q$ be obtained from $O$ by adding a vertex $v$ adjacent to
$t_1,t_2,t_3$. Then $G$ is obtained from $Q$ as in
Figure~\ref{fig:replacement}. By Lemma~\ref{expand}\textup{(ii)},
$Q$ is a simple brick. Each vertex of $O$ has the same degree in
$Q$ as in $G$. Hence
\[
             \Vb(Q)=(S\setminus W)\cup\{v\}
\]
is independent, since $t_1,t_2,t_3\in U$. As $|V(Q)|=|V(G)|-4$,
by induction $Q$ has an edge $e'$ whose ends have degree at least
four in $Q$ and for which $Q-e'$ is a brick. In particular, $e'$
is not incident with $v$. Thus $e'\in E(G[U])$, and replacing $v$
in $Q-e'$ as in Figure~\ref{fig:replacement} gives $G-e'$. By
Lemma~\ref{expand}\textup{(i)}, $G-e'$ is a brick.
\end{proof}

\section*{Declaration on the use of AI}
The authors used AI tools to assist in discussing proof
strategies, checking proofs, and improving the exposition. The
authors take full responsibility for the mathematical arguments,
results, and conclusions, all of which were carefully reviewed
and verified by them.


\begingroup
\small
\begin{thebibliography}{10}
\setlength{\itemsep}{3pt plus 1pt minus 1pt}

\bibitem{BM}
J.~A.~Bondy and U.~S.~R.~Murty,
\doi{10.1007/978-1-84628-970-5}{\emph{Graph Theory}},
Graduate Texts in Mathematics, vol.~244, Springer, London, 2008.

\bibitem{BS1419}
H.~Bruhn and M.~Stein,
\doi{10.1016/j.ejc.2013.06.045}{Minimal bricks have many vertices of small degree},
\emph{Eur. J. Combin.} \textbf{36} (2014), 261--269.

\bibitem{CFL}
G.~Chen, X.~Feng and F.~Lu,
\doi{10.1002/jgt.70134}{Existence of adjacent cubic vertices in minimal bricks},
\emph{J. Graph Theory} (2026), published online 11 September 2026.

\bibitem{CM}
G.~Chen and Y.~Ma,
\href{https://arxiv.org/abs/2611.13439}{Claw-free minimal bricks},
arXiv:2611.13439 (2026).


\bibitem{CLM0630}
M.~H.~de Carvalho, C.~L.~Lucchesi and U.~S.~R.~Murty,
\doi{10.1016/j.disc.2005.12.032}{How to build a brick},
\emph{Discrete Math.} \textbf{306} (2006), 2383--2410.

\bibitem{F2522}
X.~Feng,
\doi{10.1002/jgt.23175}{On a Norine--Thomas conjecture concerning minimal bricks},
\emph{J. Graph Theory} \textbf{108} (2025), 162--172.




\bibitem{hl}
X.~He and F.~Lu,
\doi{10.1016/j.disc.2023.113746}{The cubic vertices of solid minimal bricks},
\emph{Discrete Math.} \textbf{347} (2024), 113746.




\bibitem{LZL}
F.~Lin, L.~Zhang and F.~Lu,
\doi{10.1002/jgt.21747}{The cubic vertices of minimal bricks},
\emph{J. Graph Theory} \textbf{76} (2014), 20--33.

\bibitem{LP}
L.~Lov\'asz and M.~D.~Plummer, \emph{Matching Theory},
Annals of Discrete Mathematics, vol.~29, North-Holland, Amsterdam, 1986.

\bibitem{LCKM}
C.~L.~Lucchesi, M.~H.~de Carvalho, N.~Kothari and U.~S.~R.~Murty,
\doi{10.1137/17M1138704}{On two unsolved problems concerning matching
covered graphs}, \emph{SIAM J. Discrete Math.} \textbf{32} (2018), 1478--1504.

\bibitem{LM}
C.~L.~Lucchesi and U.~S.~R.~Murty,
\doi{10.1007/978-3-031-47504-7}{\emph{Perfect Matchings: A Theory of
Matching Covered Graphs}}, Algorithms and Computation in Mathematics,
vol.~31, Springer, Cham, 2024.

\bibitem{NT06}
S.~Norine and R.~Thomas,
\doi{10.1016/j.jctb.2005.10.005}{Minimal bricks},
\emph{J. Combin. Theory Ser.~B} \textbf{96} (2006), 505--513.
\href{https://arxiv.org/abs/1907.00305}{Corrected version, arXiv:1907.00305}.

\bibitem{NT}
S.~Norine and R.~Thomas,
\doi{10.1016/j.jctb.2007.01.002}{Generating bricks},
\emph{J. Combin. Theory Ser.~B} \textbf{97} (2007), 769--817.

\bibitem{Tutte}
W.~T.~Tutte,
\doi{10.1112/jlms/s1-22.2.107}{The factorization of linear graphs},
\emph{J. London Math. Soc.} \textbf{22} (1947), 107--111.

\bibitem{YL09}
Q.~R.~Yu and G.~Liu,
\doi{10.1007/978-3-540-93952-8}{\emph{Graph Factors and Matching Extensions}},
Higher Education Press, Beijing, and Springer, Berlin, 2009.

\end{thebibliography}
\endgroup
\end{document}